\documentclass{amsart}
\usepackage{amsmath,amssymb,amsthm,enumitem,xcolor,needspace}
\usepackage[colorlinks=true,linkcolor=blue,citecolor=blue,urlcolor=blue, pagebackref=true]{hyperref}

\newtheorem{thm}{Theorem}[section]
\newtheorem{cor}[thm]{Corollary}
\newtheorem{lem}[thm]{Lemma}
\newtheorem{prop}[thm]{Proposition}
\newtheorem{thmx}{Theorem}

\theoremstyle{definition}
\newtheorem{defn}[thm]{Definition}
\newtheorem{exam}[thm]{Example}
\newtheorem{prob}[thm]{Problem}
\newtheorem{rem}[thm]{Remark}
\newtheorem{notn}[thm]{Notation}

\DeclareMathOperator{\depth}{depth}
\DeclareMathOperator{\Inc}{Inc}
\DeclareMathOperator{\Ass}{Ass}
\DeclareMathOperator{\Min}{Min}
\DeclareMathOperator{\reg}{reg}
\DeclareMathOperator{\vv}{v}
\DeclareMathOperator{\ind}{ind}
\DeclareMathOperator{\spi}{sp}
\newcommand{\N}{\mathbb N}
\newcommand{\kk}{\Bbbk}
\def\Icc{{\mathcal I}}

\begin{document}

\title[$\vv$-numbers  of invariant chains of edge ideals and their powers]{$\vv$-numbers  of invariant chains of edge ideals and their powers}

\author{Tran Quang Hoa}
\address{University of Education, Hue University, 34 Le Loi St., Hue City, Viet Nam}
\email{tranquanghoa@hueuni.edu.vn}

\author{Do Trong Hoang}
\address{Faculty of Mathematics and Informatics, Hanoi University of Science and Technology, 1 Dai Co Viet, Bach Mai, Hanoi, Vietnam}
\email{hoang.dotrong@hust.edu.vn}


\begin{abstract}
We study the $\vv$-numbers of the ideals in an $\Inc$-invariant chain $\Icc=(I_n)_{n\ge1}$ of eventually nonzero edge ideals and of their ordinary and symbolic
powers. Let $r$ be the stability index of $\Icc$.
We show that $\vv(I_n)$ is constant for
$n\ge\max\{r,2r-3\}$, with value either $1$ or $2$, and characterize this value in terms of the graph corresponding to $I_r$. For every $k\ge2$, we determine the optimal uniform thresholds for the equalities
$\vv(I_n^k)=2k-1$ and $\vv(I_n^{(k)})=k+1$.
Moreover, we obtain explicit formulas for the minimum and maximum of $\vv(I_n^{(k)})$ over all chains with stability index $r$, in specified ranges of $n$ and $k$.
\end{abstract}

\maketitle

%=====================================================================
\section{Introduction}
%=====================================================================

Let $\kk$ be a field, $R_n=\kk[x_1,\ldots,x_n]$ the polynomial ring in $n$ variables, and $R=\bigcup_{n\ge 1}R_n=\kk[x_1,x_2,\ldots]$ the polynomial ring in infinitely many variables. Let $\N$ denote the set of positive integers and $\Inc$ the monoid of strictly increasing maps $\pi\colon\N\to\N$. The monoid $\Inc$ acts on $R$ by $\kk$-algebra endomorphisms defined by $\pi(x_i)=x_{\pi(i)}$ for all $i\in\N$. A family $\Icc=(I_n)_{n\ge 1}$, where $I_n$ is an ideal of $R_n$, is called an \emph{$\Inc$-invariant chain} if $\pi(I_m)\subseteq I_n$ for all $1\le m\le n$ and all $\pi\in\Inc$ with $\pi(m)\le n$. For $1\le m\le n$, set
\[
\Inc_{m,n}=\{\pi\in\Inc\mid \pi(m)\le n\}.
\]
By work of Cohen \cite{Co67}, Aschenbrenner--Hillar \cite{AH07}, Hillar--Sullivant \cite{HS12}, and Nagel--R\"omer \cite{NR17}, every $\Inc$-invariant chain $\Icc$ of ideals stabilizes, that is, there exists an integer $r\ge1$ such that
\[
I_n=\langle\Inc_{r,n}(I_r)\rangle_{R_n}
\quad\text{for all } n\ge r.
\]
The smallest such $r$ is called the \emph{stability index} of $\Icc$ and is denoted by $\ind(\Icc)$. The stabilization of $\Inc$-invariant chains naturally leads to the study of the asymptotic behavior of algebraic invariants of $I_n$. It was conjectured in \cite{LNNR1,LNNR2} that the regularity and projective dimension of $I_n$ are eventually linear functions of $n$.

These conjectures were confirmed for $\Inc$-invariant chains of eventually nonzero edge ideals in \cite{HNT2024,HHLNN}. More precisely, $\reg I_n$ is eventually constant, with value either
$2$ or $3$, and $\depth(R_n/I_n)$ is eventually constant as well. In this paper, we study the asymptotic behavior of the $\vv$-number of ideals in such chains.

Let $I\subsetneq R_n$ be a graded ideal. The \emph{$\vv$-number} $\vv(I)$ of $I$ was introduced by Cooper, Seceleanu, Toh\v{a}neanu, Vaz Pinto and Villarreal \cite{CSTVV20} in the context of coding theory. It is defined as the least degree of a homogeneous polynomial $f$ such that $(I:f)$ is an associated prime of $R_n/I$. The $\vv$-number has been extensively studied for monomial ideals and their powers; see, for example, \cite{FS24,JV21,KNS24,SS22,VS24}. The first question we consider in this paper is the following.

\begin{prob}\label{prob:main}
Describe the asymptotic behavior of $\vv(I_n)$ for an $\Inc$-invariant chain $\Icc=(I_n)_{n\ge1}$ of eventually nonzero edge ideals.
\end{prob}

Let $\Icc = (I_n)_{n\ge 1}$ be   an  $\Inc$-invariant chain of
eventually nonzero edge ideals with stability index $r = \ind(\Icc)$, let  $G_n$ denote  the
graph with edge ideal $I_n$, and   set
$N_r = \max\{r, 2r - 3\}$.
For $r\ge 2$, we denote by $\mathfrak C_r$  the class of all $\Inc$-invariant chains of eventually nonzero
edge ideals with stability index $r$.

Our first main result establishes the eventual constancy of $\vv(I_n)$, determines the optimal stability threshold, and characterizes its eventual value. Let $\spi(\Icc)$ denote the sparsity index of $\Icc$ (see Notation~\ref{notn:chain}). Recall that a vertex is \emph{simplicial} if its neighbors are pairwise adjacent. For the definitions of left and right pivots, see Definition~\ref{def:pivot}.

\begin{thmx}[Theorem~\ref{thm:main} and Example~\ref{sharp}]
\label{thmA}
The following statements hold for all $n\ge N_r$.
\begin{enumerate}[label=\textup{(\roman*)}]
\item $\vv(I_n)=\vv(I_{N_r})\in\{1,2\}$.
\item $\vv(I_n)=1$ if and only if $G_n^c$ has a simplicial vertex, or equivalently, if and only if $\spi(\Icc)=1$ or $\Icc$ has a left or right pivot.
\item $\vv(I_n)=2$ if and only if every vertex of $G_n$ is the isolated vertex of some induced subgraph isomorphic to $K_1\sqcup K_2$, or equivalently, if and only if $\spi(\Icc)\ge2$ and $\Icc$ has neither a left nor a right pivot.
\end{enumerate}
Moreover, $N_r$ is the smallest integer not less than $r$ for which the above assertions hold uniformly over all chains of stability index $r$.
\end{thmx}

When $\spi(\Icc)\ge 2$, it suffices to test one candidate 
vertex on each side (Lemma~\ref{pivot}). Both eventual 
values of $\vv(I_n)$ occur. For instance, the anticycles 
$C_n^c$ have $\vv(I_n)=2$ for all $n\ge 4$ 
(Example~\ref{ex:anticycle}). As consequences, we show 
that the corner condition on the edges of $G_r$ in 
Corollary~\ref{cor:corner} ensures that $\vv(I_n)=1$ 
for all $n\ge N_r$, and that $\vv(I_n)=1$ whenever 
$\reg I_n=2$ (Lemma~\ref{lem:cochordal}).

We next consider ordinary and symbolic powers. For a fixed graph $G$, Chau, H\`a, Jayanthan and Vu \cite[Theorem~2.7 and Question~2.8]{CHJV26} proved
that $\vv(I(G)^2)\le\vv(I(G)^{(2)})$ and asked when equality holds. Kumar, Minh and Vu \cite{KMV26} subsequently answered this question by means of combinatorial formulas. Hien and Vu \cite{HiV26} studied the $\vv$-stability index of edge ideals.
In contrast, we investigate the behavior of these invariants as the number of vertices varies along an $\Inc$-invariant chain.

Our second main result determines the eventual values of $\vv(I_n^k)$ and $\vv(I_n^{(k)})$.
Recall that the \emph{$\vv$-stability index} of an ideal $I$, denoted by $\operatorname{vstab}(I)$, is the smallest positive integer $s$ such that $\vv(I^k)$ is linear in $k$ for all $k\ge s$.

\begin{thmx}[Theorem~\ref{cor:second-powers}]
\label{intro:powers}
  For every $k\ge 2$, the following statements hold.
\begin{enumerate}[label=\textup{(\roman*)}]
\item For all $n\ge N_r$, we have
\[
    \vv(I_n^k)=2k-1 \quad  \text{ and } \quad  \operatorname{vstab}(I_n)=\vv(I_n)\in \{1,2\}. 
\]
\item For all $n\ge M_{r,k}:=\max\{N_r,1+(k-1)(r-1)\}$, 
we have
\[
    \vv(I_n^{(k)})=k+1.
\]
\end{enumerate}
Moreover, the thresholds $N_r$ and $M_{r,k}$ in
\textup{(i)} and \textup{(ii)}, respectively, are
optimal uniformly over all chains of stability index
$r$, among thresholds not less than $r$. 
\end{thmx}

Finally, we determine the smallest and largest possible values of $\vv(I_n^{(k)})$ among $\Inc$-invariant chains of edge ideals with a given stability index.

\begin{thmx}[Theorem~\ref{powers}]
\label{intro:extrema}
Let $r\ge 2$.   Then for every $k\ge 2$, we have
\begin{align*}
\min_{\Icc\in\mathfrak C_r}\vv(I_n^{(k)})
&=k+\left\lceil\frac{k-1}{n-1}\right\rceil
\quad\text{for all }n\ge r,\\
\max_{\Icc\in\mathfrak C_r}\vv(I_n^{(k)})
&=k+\left\lceil
\frac{k-1}{\lfloor(n-1)/(r-1)\rfloor}
\right\rceil
\quad\text{for all }n\ge N_r.
\end{align*}
For each $r$, the minimum and the maximum are attained by fixed chains for all admissible pairs $(n,k)$.
\end{thmx}

A key ingredient in the proofs of  Theorems~\ref{intro:powers} and~\ref{intro:extrema} 
is Lemma~\ref{construction}, which provides a small independent set of $G_n$ whose neighborhood is a vertex cover and whose common neighborhood contains a large 
clique. As in \cite{HHLNN,HNT2024}, the description of $E(G_n)$ in terms of integral points in right isosceles triangles plays a crucial role in our proofs. All results 
in this paper hold over an arbitrary field.

The paper is organized as follows. In 
Section~\ref{sec:prelim}, we fix notation and recall some preliminary results. In Section~\ref{sec:main}, we prove the stability theorem and the pivot criterion, 
and give some consequences and examples. In 
Section~\ref{sec:powers}, we determine the exact extremal values of the $\vv$-numbers of symbolic powers and establish optimal stability thresholds for both ordinary and symbolic powers.

\section{Preliminaries}\label{sec:prelim}

Throughout the paper, for integers $a,b$, we write
$[a,b]=\{a,a+1,\ldots,b\}$, with the convention that
$[a,b]=\emptyset$ if $a>b$. For a positive integer $b$,
we write $[b]=[1,b]$.

\subsection{\texorpdfstring{$\vv$}{v}-numbers of edge ideals}

Let $I\subsetneq R_n$ be a graded ideal of the standard
graded polynomial ring
$R_n=\bigoplus_{d\ge0}(R_n)_d$.
We write $\Ass(I)=\Ass_{R_n}(R_n/I)$ and denote by
$\Min(I)$ the set of minimal prime ideals over $I$.

For $\mathfrak p\in\Ass(I)$, the \emph{local $\vv$-number}
of $I$ at $\mathfrak p$ and the \emph{$\vv$-number}
of $I$ are defined by
\begin{align*}
\vv_{\mathfrak p}(I)
&=\min\{d\ge0\mid (I:f)=\mathfrak p
        \text{ for some }f\in(R_n)_d\},\\
\vv(I)
&=\min\{\vv_{\mathfrak p}(I)\mid
        \mathfrak p\in\Ass(I)\}.
\end{align*}

Although the definition of the $\vv$-number is algebraic, this invariant often admits combinatorial interpretations for monomial ideals. In recent years, $\vv$-numbers have been studied extensively; see, for example, 
\cite{BM25,C23,F25,FS24,KMT25,SS22}. For squarefree monomial ideals, Jaramillo and Villarreal \cite{JV21} gave a combinatorial description of the $\vv$-number in terms of clutters.

Let $G$ be a simple graph on the vertex set $[n]$
with edge set $E(G)$. The \emph{edge ideal} of $G$ is
the ideal
\[
I(G)=(x_ix_j\mid\{i,j\}\in E(G))
\]
of $R_n$.

For a vertex $v$ of $G$, its \emph{open neighborhood} and \emph{closed neighborhood} are defined by
\[
N_G(v)=\{u\in[n]\mid \{u,v\}\in E(G)\}
\quad\text{and}\quad
N_G[v]=N_G(v)\cup\{v\},
\]
respectively. More generally, for $A\subseteq[n]$, we set
\[
N_G(A)=\left(\bigcup_{v\in A}N_G(v)\right)\setminus A,
\quad N_G[A]=N_G(A)\cup A,
\quad x_A=\prod_{a\in A}x_a.
\]
For $U\subseteq[n]$, let $G\setminus U$ denote the induced subgraph of $G$ on $[n]\setminus U$.
We regard its edge ideal $I(G\setminus U)$ as an ideal of $R_n$.  

A subset $A$ of $[n]$ is called an \emph{independent set} of $G$ if it contains no edge of $G$, and a subset $C$ of $[n]$ is called a \emph{vertex cover} of $G$ if every 
edge of $G$ meets $C$. A subset $K$ of $[n]$ is called a \emph{clique} of $G$ if any two distinct vertices of $K$ are adjacent in $G$. For a positive integer $c$, a \emph{proper coloring} of $G$ with $c$ colors is a map $\kappa: [n] \to [c]$ such that $\kappa(u)\ne \kappa(v)$ for every edge $\{u,v\}\in E(G)$; the nonempty fibers $\kappa^{-1}(i)$ are called the \emph{color classes} of $\kappa$. Thus every color class is an independent set of $G$, and the color classes partition $[n]$. For $C\subseteq[n]$, denote by 
$\mathfrak p_C=(x_c\mid c\in C)$ the corresponding monomial prime ideal of $R_n$.
It is well known that the edge ideal of $G$ admits the following irredundant primary decomposition:
\[
I(G)=\bigcap_C\mathfrak p_C,
\]
where the intersection is taken over all minimal vertex covers $C$ of $G$. In particular,
\[
\Ass(I(G))=\Min(I(G))
=\{\mathfrak p_C\mid C\text{ is a minimal vertex cover of }G\}.
\]
We recall the following facts on edge ideals and their $\vv$-numbers.
\begin{lem}[{\rm cf.\
\cite[Lemma~3.4 and Theorem~3.5]{JV21}}]
\label{lem:JV}
Let $G$ be a graph on $[n]$ with $E(G)\ne\emptyset$, 
and let $I=I(G)$.
\begin{enumerate}[label=\textup{(\roman*)}]
\item If $A$ is an independent set of $G$, then
$(I:x_A)=\mathfrak p_{N_G(A)}+I(G\setminus N_G[A])$.
\item $\vv(I)=\min\{|A|\mid A\subseteq[n]\text{ is independent 
and }N_G(A)\text{ is a vertex cover}\}$.
\item $\vv(I)\ge1$, and $\vv(I)=1$ if and only if there 
is a vertex $b\in[n]$ such that $[n]\setminus N_G[b]$ 
is an independent set of $G$.
\end{enumerate}
\end{lem}
Let $A$ be an independent set of $G$.
Every maximal independent set containing $A$ is contained in $[n]\setminus N_G(A)$. Conversely, each vertex of $[n]\setminus N_G(A)$ belongs to some maximal
independent set containing $A$. Hence $A$ is contained in a unique maximal independent set if and only if
$[n]\setminus N_G(A)$ is independent, or equivalently, $N_G(A)$ is a vertex cover.

The complement of $G$ is denoted by $G^c$. A graph $G$ is called \emph{chordal} if it has no induced cycle of length at least $4$, and \emph{cochordal} if $G^c$ is chordal. An \emph{anticycle} is the complement $C_m^c$ 
of a cycle $C_m$ with $m\ge4$.

By Fr\"oberg's theorem \cite{Fr90}, for a graph $G$ with at least one edge, $\reg I(G)=2$ if and only if $G$ is cochordal.

A vertex $v$ of a graph $G$ is called \emph{simplicial} if $N_G(v)$ is a clique of $G$.

\begin{lem}
\label{lem:cochordal}
Let $G$ be a graph on $[n]$ with $E(G)\ne\emptyset$. 
Then $\vv(I(G))=1$ if and only if $G^c$ has a simplicial vertex. In particular, if $G$ is cochordal (equivalently, 
$\reg I(G)=2$), then $\vv(I(G))=1$.
\end{lem}

\begin{proof}
For every vertex $b\in[n]$, we have 
$N_{G^c}(b)=[n]\setminus N_G[b]$. Thus $b$ is simplicial in $G^c$ if and only if $[n]\setminus N_G[b]$ is a clique of $G^c$, or equivalently, an independent set of $G$. 
The first assertion follows from Lemma~\ref{lem:JV}(iii).

If $G$ is cochordal, then $G^c$ has a simplicial vertex by Dirac's theorem \cite{Dir61}, and hence $\vv(I(G))=1$ by the first assertion. The remaining assertion follows from Fr\"oberg's theorem.
\end{proof}

\subsection{\texorpdfstring{$\vv$}{v}-numbers of powers of edge ideals}
\label{sec:powers-prelim}

Let $G$ be a graph on $[n]$ with at least one edge, and put $I=I(G)$. Throughout this subsection, $F$ runs through the maximal independent sets of $G$, and we set
$Q_F=\mathfrak p_{[n]\setminus F}$.
Since the minimal vertex covers of $G$ are precisely the complements of its maximal independent sets, we have
\[
I=\bigcap_F Q_F,
\]
where the primes $Q_F$ are pairwise incomparable. For every $k\ge1$, the $k$th symbolic power of $I$ is given by
\[
I^{(k)}=\bigcap_F Q_F^k,
\qquad
\Ass(I^{(k)})=\{Q_F\mid F\text{ is a maximal independent set of }G\}.
\]

For a nonzero proper graded ideal $J$, the function
$k\mapsto\vv(J^k)$ is eventually linear by \cite{FS24}.
The $\vv$-stability index $\operatorname{vstab}(J)$
was introduced by Biswas, Mandal and Saha \cite{BMS}
and further studied by Hien and Vu \cite{HiV26}.

For a connected graph $G$ with at least one edge, Biswas, Mandal and Saha \cite[Theorem~5.1]{BMS} proved that
$\vv(I(G)^k)=2k-1$ for all $k\ge |E(G)|+1$.
Hien and Vu \cite[Lemma~2.2]{HiV26} further showed that
\[
\operatorname{vstab}(I(G))
=\min\{t\ge1\mid \vv(I(G)^t)=2t-1\}.
\]

The following lemma is a direct consequence of \cite[Theorem~1(a)]{GRV}.

\begin{lem}\label{lem:monomial-witness}
Let $J$ be a proper monomial ideal of $R_n$ and let
$\mathfrak p\in\Ass(J)$.
Then there exists a monomial $u$ of degree
$\vv_{\mathfrak p}(J)$ such that $(J:u)=\mathfrak p$.
\end{lem}

\begin{proof}
Choose a homogeneous polynomial $f$ of degree
$\vv_{\mathfrak p}(J)$ such that $(J:f)=\mathfrak p$.
Write $f=\sum_{j=1}^t c_ju_j$, where the $u_j$ are
distinct monomials and $c_j\ne0$.

Since $J$ and $\mathfrak p$ are monomial ideals, we have
\[
\mathfrak p\subseteq
\bigcap_{j=1}^t(J:u_j)
\subseteq(J:f)=\mathfrak p.
\]
As $\mathfrak p$ is prime, $(J:u_j)=\mathfrak p$
for some $j\in[t]$.
Since $\deg u_j=\vv_{\mathfrak p}(J)$,
the assertion follows.
\end{proof}
For a monomial $u=x_1^{a_1}\cdots x_n^{a_n}$ and a subset
$B\subseteq[n]$, set
\[
w(B)=\sum_{i\in B}a_i.
\]
We call $w(B)$ the weight of $B$ with respect to $u$.

The first assertion of the following lemma is
\cite[Lemma~2.3]{CHJV26} expressed in terms of maximal
independent sets.

\begin{lem}\label{weights}
Let $k\ge2$ and let $u$ be a monomial of degree $d$.
Then $(I^{(k)}:u)$ is prime if and only if there exists a unique maximal independent set $F_0$ such that
\[
w(F_0)=d-k+1
\qquad\text{and}\qquad
w(F)\le d-k\quad\text{for all }F\ne F_0.
\]
In particular, $\vv(I^{(k)})\ge k+1$, with equality if and only if the vertices of $G$ admit nonnegative integer weights of total weight $k+1$ such that exactly one maximal independent set has weight two and all others have weight at most one.
\end{lem}
\begin{proof}
Since the degree of $u$ in the variables generating
$Q_F$ is $d-w(F)$, we have
\[
(I^{(k)}:u)
=\bigcap_F Q_F^{\max\{0,k-d+w(F)\}}.
\]
Since the primes $Q_F$ are nonzero and pairwise
incomparable, this intersection is prime if and only
if exactly one exponent is one and all the others
are zero. This proves the first assertion. 

By Lemma~\ref{lem:monomial-witness}, it suffices to consider monomials for the remaining assertions.
Let $u$ be a monomial of degree $d$ such that
$(I^{(k)}:u)$ is prime, and let $F_0$ be as in the first assertion.

Since $G$ has at least one edge, it has at least two maximal independent sets. For any $F\ne F_0$, we have
\[
0\le w(F)\le d-k,
\]
so $d\ge k$.
If $d=k$, then $w(F_0)=1$ and $w(F)=0$ for all $F\ne F_0$. Every vertex belongs to some maximal independent set, so every vertex of positive weight lies in $F_0$. Consequently,
\[
d=w(F_0)=1,
\]
contrary to $d=k\ge2$.
Thus $\vv(I^{(k)})\ge k+1$.

For $d=k+1$, the first assertion gives
\[
w(F_0)=2
\qquad\text{and}\qquad
w(F)\le1\quad\text{for all }F\ne F_0.
\]
Since nonnegative integer vertex weights correspond to monomials of the same total degree, the first assertion also gives the converse. This proves the characterization of equality.
\end{proof}
\begin{prop}\label{prop:power-criterion}
Let $k\ge2$.
\begin{enumerate}[label=\textup{(\roman*)}]
\item If there exists a nonempty independent set $A$ with
$|A|\le2$ such that $N_G(A)$ is a vertex cover and the
vertices in $A$ have a common neighbor, then
$\vv(I^k)=2k-1$.

\item We have $\vv(I^{(k)})=k+1$ if and only if there exists
a nonempty independent set $A$ with $|A|\le2$ such that
$N_G(A)$ is a vertex cover and the common neighbors of the
vertices in $A$ contain a clique of size $k-1$.
\end{enumerate}
\end{prop}
\begin{proof}
(i) Write $A=\{a,b\}$, allowing $a=b$, and let $z$ be a common neighbor of the vertices in $A$. Set
\[
u=x_ax_bx_z(x_ax_z)^{k-2}
\qquad\text{and}\qquad
\mathfrak p=\mathfrak p_{N_G(A)}.
\]
If $i\in N_G(a)$, then
\[
x_i u=(x_ix_a)(x_bx_z)(x_ax_z)^{k-2}\in I^k.
\]
If $i\in N_G(b)$, then
\[
x_i u=(x_ix_b)(x_ax_z)^{k-1}\in I^k.
\]
Hence $\mathfrak p\subseteq(I^k:u)$.

Since $N_G(A)$ is a vertex cover, we have
$I^k\subseteq\mathfrak p^k$.
Moreover, $u$ has degree $k-1$ in the variables generating $\mathfrak p$. Thus
\[
(I^k:u)\subseteq(\mathfrak p^k:u)=\mathfrak p.
\]
Consequently, $(I^k:u)=\mathfrak p$, and
$\vv(I^k)\le\deg u=2k-1$.

The reverse inequality follows from the fact that
$I^k$ is generated in degree $2k$.
Therefore $\vv(I^k)=2k-1$.

(ii) Suppose first that such a set $A=\{a,b\}$ and such a clique $C$ exist, allowing $a=b$.
Assign weight one to each vertex of $C$ and one unit of weight to each of $a,b$, counting twice if $a=b$.
Give all other vertices weight zero.

Since $N_G(A)$ is a vertex cover, the unique maximal independent set containing $A$ is $[n]\setminus N_G(A)$.
This set has weight two.
Every other maximal independent set misses at least
one vertex of $A$. If it meets $A$, then it contains
no vertex of $C$. If it is disjoint from $A$, then
it contains at most one vertex of $C$, since $C$ is
a clique. In either case, its weight is at most one.

The total weight is $k+1$, so Lemma~\ref{weights}
gives $\vv(I^{(k)})=k+1$.

Conversely, assume that $\vv(I^{(k)})=k+1$ and take
vertex weights as in Lemma~\ref{weights}.
Let $F_0$ be the unique maximal independent set of weight
two, and let $A$ consist of the positive-weight vertices
in $F_0$.
Then $1\le |A|\le2$, and $F_0$ is the only maximal
independent set containing $A$.
Hence $N_G(A)$ is a vertex cover by the observation
following Lemma~\ref{lem:JV}.

Every positive-weight vertex outside $F_0$ has weight one,
since it belongs to a maximal independent set other than
$F_0$.
Any two such vertices must be adjacent, since otherwise they would belong to a maximal independent set distinct from $F_0$ and of weight at least two.
Similarly, each such vertex must be adjacent to every vertex of $A$.

The total weight outside $F_0$ is $k-1$.
Thus the positive-weight vertices outside $F_0$ form
a clique of size $k-1$ in the common neighborhood of $A$.
\end{proof}

Part \textup{(ii)} for $k=2$ also follows from
\cite[Theorem~4.7]{KMV26}.
For connected graphs, Hien and Vu \cite[Lemma~2.2]{HiV26} showed that if $\vv(I^t)=2t-1$ for some $t\ge1$, then
$\vv(I^k)=2k-1$ for all $k\ge t$.

The following two estimates will be used in
Section~\ref{sec:powers}.

\begin{lem}\label{lem:coloring}
If $G$ admits a proper coloring with $c\ge2$ colors, then
\[
\vv(I^{(k)})\ge k+\left\lceil\frac{k-1}{c-1}\right\rceil
\qquad\text{for all }k\ge2.
\]
\end{lem}
\begin{proof}
Let $d=\vv(I^{(k)})$.
By Lemmas~\ref{lem:monomial-witness} and~\ref{weights},
there are nonnegative integer vertex weights of total weight $d$ such that exactly one maximal independent set $F_0$ has weight $d-k+1$ and all others have weight
at most $d-k$. Moreover, $d\ge k+1$.

Each color class is contained in a maximal independent set and hence has weight at most $d-k+1$.
If two color classes had weight $d-k+1$, both would be contained in $F_0$. Since they are disjoint, we would have
\[
d-k+1=w(F_0)\ge 2(d-k+1)>d-k+1,
\]
a contradiction.

Thus at most one color class has weight $d-k+1$,
and all others have weight at most $d-k$.
Summing the weights of the color classes gives
\[
d\le d-k+1+(c-1)(d-k).
\]
Rearranging and using that $d$ is an integer, we obtain
\[
d\ge k+\left\lceil\frac{k-1}{c-1}\right\rceil.
\]
This proves the desired inequality.
\end{proof}
\begin{lem}\label{lem:clique-upper}
Suppose that $G$ contains a nonempty independent set $A$ with $|A|\le2$ such that $N_G(A)$ is a vertex cover.
If the common neighbors of the vertices in $A$ contain a clique of size $q\ge1$, then
\[
\vv(I^{(k)})\le k+\left\lceil\frac{k-1}{q}\right\rceil
\qquad\text{for all }k\ge2.
\]
\end{lem}
\begin{proof}
Let $C$ be a clique of size $q$ in the common neighborhood of the vertices in $A$, and set
\[
t=\left\lceil\frac{k-1}{q}\right\rceil.
\]
Assign nonnegative integer weights to the vertices of $C$ with sum $k-1$, each at most $t$.
Assign positive integer weights to the vertices of $A$ with sum $t+1$, each at most $t$ if $|A|=2$.
Give all remaining vertices weight zero.

Since $N_G(A)$ is a vertex cover, the unique maximal independent set containing $A$ is
$F_0=[n]\setminus N_G(A)$, of weight $t+1$.
Every other maximal independent set meeting $A$ contains no vertex of $C$ and has weight at most $t$.
A maximal independent set disjoint from $A$ contains at most one vertex of $C$ and also has weight at most $t$.

The total weight is $k+t$.
Thus Lemma~\ref{weights} gives
\[
\vv(I^{(k)})\le k+t
=k+\left\lceil\frac{k-1}{q}\right\rceil.
\qedhere
\]
\end{proof}

Finally, we compute the $\vv$-numbers of ordinary powers and the symbolic square of the edge ideal of a disjoint union of two complete graphs. These values will be used to establish the sharpness of our stability thresholds.
The formula for ordinary powers also follows from the results on powers of sums of ideals in
\cite[Corollary~4.2]{FM25}. We give a direct proof
for completeness.

\begin{lem}\label{lem:two-cliques}
Let $G$ be the disjoint union of two complete graphs on at least two vertices each, and put $I=I(G)$. Then
\[
\vv(I^k)=2k\quad\text{for all }k\ge2,
\qquad
\vv(I^{(2)})=4.
\]
\end{lem}

\begin{proof}
Write $U,V$ for the vertex sets of the two complete graphs.
By Lemma~\ref{lem:monomial-witness}, it suffices to consider monomial witnesses.

Since $I^k$ is generated in degree $2k$, we have
$\vv(I^k)\ge2k-1$.
Let $u$ be a monomial of degree $2k-1$.
Its degree in the variables of one of $U,V$, say $U$, is even.
For every $i\in U$, the monomial $x_i u$ has odd degree in the variables of both $U$ and $V$, so it cannot be a product of $k$ edge monomials.

Thus $(I^k:u)$ contains no variable $x_i$ with $i\in U$.
On the other hand, it contains the $k$th power of every edge monomial of the complete graph on $U$.
Since $|U|\ge2$, the ideal $(I^k:u)$ cannot be prime. It follows that
\[
\vv(I^k)\ge2k.
\]

Choose distinct vertices $a,z\in U$ and a vertex $b\in V$. Set
\[
u=x_a^kx_z^{k-1}x_b
\qquad\text{and}\qquad
\mathfrak p=\mathfrak p_{[n]\setminus\{a,b\}}.
\]
If $i\in U\setminus\{a\}$, then $x_i u$ is divisible by
$(x_ax_z)^{k-1}(x_ax_i)$.
If $i\in V\setminus\{b\}$, then $x_i u$ is divisible by
$(x_ax_z)^{k-1}(x_bx_i)$.
Hence $\mathfrak p\subseteq(I^k:u)$.

Since $I\subseteq\mathfrak p$ and the degree of $u$ in the variables generating $\mathfrak p$ is $k-1$, we have
\[
(I^k:u)\subseteq(\mathfrak p^k:u)=\mathfrak p.
\]
Thus $(I^k:u)=\mathfrak p$.
Since $\deg u=2k$, we obtain $\vv(I^k)\le2k$.
Together with the preceding inequality, this gives
$\vv(I^k)=2k$.

For the symbolic square, every maximal independent set
of $G$ consists of one vertex from each of $U$ and $V$.
Thus any independent set whose neighborhood is a vertex
cover meets both components and has no common neighbor.
By Lemma~\ref{weights} and
Proposition~\ref{prop:power-criterion}(ii), we have
$\vv(I^{(2)})>3$.

Choose $a'\in U\setminus\{a\}$ and set
$w=x_a^2x_{a'}x_b$.
Among the maximal independent sets of $G$, only $\{a,b\}$ has weight three with respect to $w$, and all others have weight at most two.
By the colon formula in the proof of Lemma~\ref{weights},
\[
(I^{(2)}:w)=\mathfrak p.
\]
Since $\deg w=4$, we conclude that $\vv(I^{(2)})=4$.
\end{proof}

\subsection{Invariant chains of edge ideals}

An $\Inc$-invariant chain $\Icc=(I_n)_{n\ge1}$ is called a chain of \emph{edge ideals} if each $I_n$ is generated by squarefree quadratic monomials, that is, $I_n=I(G_n)$ for some graph $G_n$ on $[n]$. We call $G_n$ the graph \emph{corresponding} to $I_n$.

As in \cite{HHLNN,HNT2024}, we introduce the following notation. Throughout the rest of the paper, $\Icc$ denotes a chain as in Notation~\ref{notn:chain}, and the notation 
introduced there will be used without further mention.

\Needspace{6\baselineskip}
\begin{notn}
\label{notn:chain}
\hfill
\begin{enumerate}[label=\textup{(\arabic*)}]
\item Let $\Icc=(I_n)_{n\ge 1}$ be an $\Inc$-invariant chain of eventually nonzero edge ideals with stability index $r=\ind(\Icc)$. For $n\ge1$, let $G_n$ be the graph corresponding to $I_n$. Since 
$I_n=\langle\Inc_{r,n}(I_r)\rangle_{R_n}$ for all $n\ge r$, we have $I_r\ne0$ and $r\ge2$. We always assume that
\[
E(G_r)=\{\{i_1,j_1\},\ldots,\{i_s,j_s\}\}
\]
with $i_t<j_t$, $i_1\le\cdots\le i_s$, and moreover, 
if $i_t=i_{t+1}$, then $j_t<j_{t+1}$. Set
\[
q=\max\{t\in[s]\mid i_t=i_1\},\qquad
p=\max_{t\in[s]}j_t,\qquad
m=\min_{t\in[s]}j_t.
\]
Thus $j_q=\max\{j_t\mid i_t=i_1\}$.
Moreover, we write $(i,j)\in E(G_n)$ if 
$\{i,j\}\in E(G_n)$ and $i<j$.

\item For $(i,j)\in\N^2$ and an integer $d\ge0$, denote by $\Delta((i,j),d)$ the right isosceles triangle with vertices $(i,j)$, $(i,j+d)$, and $(i+d,j+d)$.

\item The \emph{sparsity index} of $\Icc$ is defined by
\[
\spi(\Icc)=\spi(I_r)=\min\{j_t-i_t\mid 1\le t\le s\}.
\]
Clearly, $1\le\spi(\Icc)\le r-1$.

\item Given $r\ge2$ and a nonzero edge ideal 
$I_r\subseteq R_r$, the chain \emph{generated by} $I_r$ is the $\Inc$-invariant chain defined by
\[
I_n=
\begin{cases}
0 & \text{if } n<r,\\
\langle\Inc_{r,n}(I_r)\rangle_{R_n} & \text{if } n\ge r.
\end{cases}
\]
Since $I_{r-1}=0\ne I_r$, the stability index of this 
chain is $r$.
\end{enumerate}
\end{notn}
The following observation is useful for testing membership in $I_n$.

\begin{lem}[{\cite[Lemma~3.3]{HNT2024}}]
\label{lem:triangle}
Let $1\le i<j\le r$ and $n\ge r$ be positive integers. 
Then for $1\le k<l\le n$, the following are equivalent:
\begin{enumerate}[label=\textup{(\roman*)}]
\item $x_kx_l\in\Inc_{r,n}(x_ix_j)$;
\item $0\le k-i\le l-j\le n-r$;
\item $(k,l)\in\Delta((i,j),n-r)$.
\end{enumerate}
In particular, for $n\ge r$, we have $(k,l)\in E(G_n)$ 
if and only if $0\le k-i_t\le l-j_t\le n-r$ for some 
$t\in[s]$.
\end{lem}
The following consequences of Lemma~\ref{lem:triangle} 
will be used repeatedly.

\Needspace{4\baselineskip}
\begin{lem}
\label{lem:basic}
Let $n\ge r$. The following statements hold.
\begin{enumerate}[label=\textup{(\roman*)}]
\item $E(G_r)\subseteq E(G_n)$.
\item If $(k,l)\in E(G_n)$, then $l-k\ge\spi(\Icc)$. 
In particular, every set of vertices whose pairwise distances are less than $\spi(\Icc)$ is independent in $G_n$.
\item If $k,l\in[r,n-r]$ and $l-k\ge\spi(\Icc)$, then $(k,l)\in E(G_n)$.
\end{enumerate}
\end{lem}

\begin{proof}
(i) This follows immediately from
Lemma~\ref{lem:triangle}, by taking
$(k,l)=(i_t,j_t)$ for every $t\in[s]$. 

(ii) By Lemma~\ref{lem:triangle}, there is a $t\in[s]$ such that $0\le k-i_t\le l-j_t\le n-r$. Thus
\[
l-k\ge j_t-i_t\ge\spi(\Icc).
\]
The remaining assertion follows immediately.

(iii) Choose $t\in[s]$ such that 
$j_t-i_t=\spi(\Icc)$. Since $k,l\in[r,n-r]$ and 
$l-k\ge\spi(\Icc)$, we have
\[
0\le k-i_t\le l-j_t\le n-r.
\]
The assertion follows from Lemma~\ref{lem:triangle}.
\end{proof}
We will also use the chain obtained by reversing the order of the variables.
For $n\ge1$, let $\tau_n$ be the automorphism of $R_n$ given by
$\tau_n(x_k)=x_{n+1-k}$ for $k\in[n]$.

\begin{lem}
\label{lem:reverse}
Define $\Icc^\ast=(I_n^\ast)_{n\ge1}$ by $I_n^\ast=0$ for $n<r$
and $I_n^\ast=\tau_n(I_n)$ for $n\ge r$, and let $G_n^\ast$ be
the graph corresponding to $I_n^\ast$. Then $\Icc^\ast$ is an
$\Inc$-invariant chain of eventually nonzero edge ideals with
$\ind(\Icc^\ast)=r$ and $\spi(\Icc^\ast)=\spi(\Icc)$. Moreover,
\[
E(G_r^\ast)=
\{\{r+1-j_t,\,r+1-i_t\}\mid t\in[s]\}.
\]
For every $n\ge r$, the map $k\mapsto n+1-k$ is a graph
isomorphism from $G_n$ to $G_n^\ast$.
\end{lem}

\begin{proof}
Let $n\ge r$ and $k<l$ be integers. For $t\in[s]$, put
\[
k'=n+1-l,\qquad l'=n+1-k,\qquad
i'_t=r+1-j_t,\qquad j'_t=r+1-i_t.
\]
Then
\[
k'-i'_t=(n-r)-(l-j_t),\qquad
l'-j'_t=(n-r)-(k-i_t).
\]
Hence
\[
0\le k-i_t\le l-j_t\le n-r
\]
if and only if
\[
0\le k'-i'_t\le l'-j'_t\le n-r.
\]
By Lemma~\ref{lem:triangle}, $(k,l)\in E(G_n)$ if and only if
$x_{k'}x_{l'}\in\Inc_{r,n}(x_{i'_t}x_{j'_t})$ for some $t\in[s]$.
Taking $n=r$ gives the asserted description of $E(G_r^\ast)$.
For every $n\ge r$, we thus obtain
\[
I_n^\ast=\langle\Inc_{r,n}(I_r^\ast)\rangle_{R_n}.
\]

By \cite[Lemma~3.1]{HKL}, we have
\[
\Inc_{r,n}=\Inc_{m,n}\circ\Inc_{r,m}
\quad\text{for } r\le m\le n.
\]
It follows that
\[
\langle\Inc_{m,n}(I_m^\ast)\rangle_{R_n}=I_n^\ast
\quad\text{for all } n\ge m\ge r.
\]
Since $I_m^\ast=0$ for $m<r$, the chain $\Icc^\ast$ is
$\Inc$-invariant. 
Moreover, $I_{r-1}^\ast=0\ne I_r^\ast$,
so $\ind(\Icc^\ast)=r$.

Finally,
\[
(r+1-i_t)-(r+1-j_t)=j_t-i_t
\quad\text{for all }t\in[s],
\]
which gives $\spi(\Icc^\ast)=\spi(\Icc)$. 

The graph isomorphism follows directly from $I_n^\ast=\tau_n(I_n)$.
\end{proof}

%=====================================================================
\section{Stability of the \texorpdfstring{$\vv$}{v}-number}
\label{sec:main}

Set $N_r=\max\{r,2r-3\}$ and write
\[
\sigma=\spi(\Icc),\qquad
i_0=\min\{i_t\mid j_t-i_t=\sigma\},\qquad
j_0=i_0+\sigma.
\]
The following proposition is the first step in the proof of Theorem~\ref{thmA}.
\begin{prop}
\label{prop:upper}
Let $n\ge N_r$. Set
\[
c=\min\{i_t\mid j_t\ge i_s\},\qquad
a=\max\{i_0,c\},\qquad b=a+\sigma-1.
\]
Then $A=\{a,b\}$ is an independent set of $G_n$ and
$N_{G_n}(A)$ is a vertex cover of $G_n$.
In particular,
\[
1\le\vv(I_n)\le\min\{2,\sigma\}.
\]
\end{prop}

\begin{proof}
Since $j_s>i_s$, the integer $c$ is well defined.
Moreover, $i_0\le i_s$ and $c\le i_s$, so $a\le i_s$.
As $j_s-i_s\ge\sigma$ and $j_s\le r$, we have
$i_s\le r-\sigma$, whence $b\le r-1$.
Since $b-a=\sigma-1$, Lemma~\ref{lem:basic}(ii) shows that $A$ is independent in $G_n$.

Put $d=n-r$ and choose $e$ such that $(c,e)\in E(G_r)$
and $e\ge i_s$. Let $h=\max\{j_0,e\}$.
Then $h\ge i_s$ and $h\ge b+1$.
Indeed, if $a=i_0$, then $j_0=b+1$.
If $a=c$, then $e\ge c+\sigma=b+1$.

\smallskip\noindent\textbf{Claim.}
$a$ is adjacent to every vertex in $[b+1,d+h]$.

\smallskip\noindent\textit{Proof of the claim.}
Let $v\in[b+1,d+h]$. Since $d\ge r-3$ and $j_0\ge2$,
we have $r\le d+j_0+1$. Moreover,
\[
a+e-c\le d+j_0+1.
\]
Indeed, if $a=c$, then $a+e-c=e\le r$.
If $a=i_0$, then, using $j_0=i_0+\sigma$ and $\sigma\ge1$,
we obtain
\[
a+e-c\le i_0+r-1\le d+j_0+1.
\]

If $v\le d+j_0$, then, since $v\ge b+1=a+\sigma$,
we have
\[
0\le a-i_0\le v-j_0\le d.
\]
Thus $(a,v)\in E(G_n)$ by Lemma~\ref{lem:triangle}.

If $v>d+j_0$, then $v\le d+e$ and
\[
0\le a-c\le v-e\le d,
\]
since $v\ge d+j_0+1\ge a+e-c$.
Applying Lemma~\ref{lem:triangle} to $(c,e)$ gives
$(a,v)\in E(G_n)$.
This proves the claim.

We now show that $N_{G_n}(A)$ is a vertex cover of $G_n$.
Suppose to the contrary that some edge $(u,v)$ of $G_n$ has neither endpoint in $N_{G_n}(A)$. By Lemma~\ref{lem:triangle},
there exists $t\in[s]$ such that
\[
0\le u-i_t\le v-j_t\le d.
\]

If $v\le b$, then
\[
u\le v-\sigma\le b-\sigma=a-1.
\]
Moreover, $b\le r-1\le d+j_t$. Since
$u-i_t\le v-j_t\le b-j_t$, we obtain
\[
0\le u-i_t\le b-j_t\le d.
\]
Thus $(u,b)\in E(G_n)$ by Lemma~\ref{lem:triangle}.
As $b\in A$, this contradicts $u\notin N_{G_n}(A)$.

Suppose now that $v>b$. By the claim and
$v\notin N_{G_n}(A)$, we have $v>d+h$.
On the other hand,
\[
u\le d+i_t\le d+i_s\le d+h.
\]
The claim and $u\notin N_{G_n}(A)$ therefore give $u\le b$.
Consequently,
\[
v-b\ge d+h+1-b\ge d+2\ge r-1\ge j_t-i_t.
\]
Together with $i_t\le u\le b$ and $v\le d+j_t$, this yields
\[
0\le b-i_t\le v-j_t\le d.
\]
By Lemma~\ref{lem:triangle}, $(b,v)\in E(G_n)$.
Since $b\in A$, this contradicts $v\notin N_{G_n}(A)$.

Hence $N_{G_n}(A)$ is a vertex cover of $G_n$.

Finally, Lemma~\ref{lem:JV}(ii) and (iii) give
\[
1\le\vv(I_n)\le |A|=\min\{2,\sigma\}.
\]
This completes the proof of the proposition.
\end{proof}
\subsection{Pivots}

For each $a\in\N$, set
\[
T(a)=\{t\in[s]\mid i_t\le a\}.
\]
If $T(a)\ne\emptyset$, set
\[
\lambda(a)=\min_{t\in T(a)}(j_t-i_t),\qquad
\rho(a)=a+\lambda(a),\qquad
p(a)=\max_{t\in T(a)}j_t.
\]
If $T(a)=\emptyset$, we set
$\lambda(a)=\rho(a)=\infty$ and $p(a)=0$.
Note that $\lambda(a)=\sigma$ for all $a\ge i_0$.

\begin{defn}
\label{def:pivot}
Assume that $\sigma\ge2$. A positive integer $a$ is called
a \emph{left pivot} of $\Icc$ if the following conditions hold:
\begin{enumerate}[label=\textup{(P\arabic*)}]
\item $(a,m)\in E(G_r)$;
\item $i_s\le p(a)$;
\item $p(a)=p(m-1)$.
\end{enumerate}
A positive integer $a$ is called a \emph{right pivot} of $\Icc$
if it is a left pivot of the chain $\Icc^\ast$ defined in
Lemma~\ref{lem:reverse}.
\end{defn}

\begin{lem}\label{pivot}
Assume that $\sigma\ge2$.
For every $a\in\N$, we have $\rho(a)\ge m$, with
equality if and only if $(a,m)\in E(G_r)$.
In this case, $a\le i_0$.
Moreover, set
\[a_0=\max\{i_t\mid j_t=m\}.\]
Then $\Icc$ has a left pivot if and only if
$p(a_0)\ge i_s$ and $p(a_0)=p(m-1)$.
\end{lem}

\begin{proof}
If $T(a)=\emptyset$, then $\rho(a)=\infty>m$.
Otherwise, for every $t\in T(a)$, we have
\[
a+j_t-i_t\ge j_t\ge m,
\]
with equality throughout if and only if $a=i_t$
and $j_t=m$.
This proves the first assertion.
Moreover, if $a>i_0$, then
$\rho(a)=a+\sigma>j_0\ge m$.
Hence $\rho(a)=m$ implies $a\le i_0$.

For the last assertion, note that $p$ is nondecreasing
and that any $a$ satisfying \textup{(P1)} satisfies
$a\le a_0\le m-2$.
If $a$ is a left pivot of $\Icc$, then
\[
i_s\le p(a)\le p(a_0)\le p(m-1)=p(a).
\]
Thus $p(a_0)\ge i_s$ and $p(a_0)=p(m-1)$.
Conversely, if these two conditions hold, then $a_0$
satisfies \textup{(P2)} and \textup{(P3)}.
Since $(a_0,m)\in E(G_r)$, it also satisfies
\textup{(P1)}.
Hence $a_0$ is a left pivot of $\Icc$.
\end{proof}

\begin{prop}\label{prop:pivot}
Assume that $n\ge N_r$ and $\sigma\ge2$.
For every $a\in[r-1]$, the vertex $a$ is simplicial
in $G_n^c$ if and only if $a$ is a left pivot of $\Icc$.
\end{prop}

\begin{proof}
If $a<i_1$, then $a$ is isolated in $G_n$.
Since $G_n$ has at least one edge, the vertex $a$
is not simplicial in $G_n^c$.
Moreover, $a$ is not a left pivot of $\Icc$,
since \textup{(P1)} does not hold.

If $a>i_0$, then neither $a-1$ nor $a+\sigma-1$
is adjacent to $a$ in $G_n$ by Lemma~\ref{lem:basic}(ii).
On the other hand, since
\[
0\le a-1-i_0=(a+\sigma-1)-j_0
\le r-3\le n-r,
\]
Lemma~\ref{lem:triangle} gives
$(a-1,a+\sigma-1)\in E(G_n)$.
Thus $a$ is not simplicial in $G_n^c$.
By Lemma~\ref{pivot}, $a$ is not a left pivot of $\Icc$
either.

It remains to consider the case $i_1\le a\le i_0$.
Since $\sigma\ge2$, we have $j_t\ge3$ for every $t\in[s]$.
As $n-r\ge r-3$, it follows that $n-r+j_t\ge r$.
Thus, by Lemma~\ref{lem:triangle}, for $1\le u<v\le r$,
we have $(u,v)\in E(G_n)$ if and only if $v\ge\rho(u)$.

Suppose first that $\rho(a)>m$.
By Lemma~\ref{pivot}, we have $\rho(a_0)=m$.
If $m>a$, take $k=a_0$.
If $m\le a$, then $a_0<a$.
Since $\lambda$ is nonincreasing, we have
$\rho(u+1)\le\rho(u)+1$ for every $u\ge i_1$.
Together with $\rho(a_0)=m\le a$ and $\rho(a)\ge a+2$,
this implies that there exists $k\in[a_0,a-1]$ such that
$\rho(k)=a+1$.
In both cases,
\[
a<\rho(k)<\rho(a),\qquad \rho(k)\le r,\qquad k\ne a.
\]
In particular, $(k,\rho(k))\in E(G_n)$.
Since $a<\rho(k)<\rho(a)$, the vertex $\rho(k)$
is not adjacent to $a$ in $G_n$.
Moreover, if $k<a$, then $a<\rho(k)$,
whereas if $k>a$, then $k<\rho(k)<\rho(a)$.
In either case, $k$ is not adjacent to $a$ in $G_n$.
Therefore $a$ is not simplicial in $G_n^c$.
By Lemma~\ref{pivot}, \textup{(P1)} does not hold,
so $a$ is not a left pivot of $\Icc$.

Assume now that $\rho(a)=m$, or equivalently, that
\textup{(P1)} holds.
Since $a\le m-2$, for every $t\in T(a)$ we have
\[
a+j_t-i_t\le m-2+r-1=r+m-3
\le n-r+j_t.
\]
Thus all the intervals $[a+j_t-i_t,n-r+j_t]$,
where $t\in T(a)$, contain $r+m-3$, and their union is
$[m,n-r+p(a)]$.
Since $a<m$, no vertex smaller than $a$ is adjacent
to $a$ in $G_n$.
By Lemma~\ref{lem:triangle}, it follows that
\[
[n]\setminus N_{G_n}[a]=X\cup Y,
\]
where
\[
X=[m-1]\setminus\{a\}\qquad\text{and}\qquad
Y=[n-r+p(a)+1,n].
\]

By the definition of $m$, the set $X$ is independent
in $G_n$.
We next show that $Y$ is independent if and only if
\textup{(P2)} holds.
Indeed, by Lemma~\ref{lem:triangle}, an edge $(u,v)$
with $u,v\in Y$ must arise from some $(i_t,j_t)$ with
\[
i_t\ge u-(n-r)>p(a).
\]
Conversely, if $i_t>p(a)$, then
$(n-r+i_t,n-r+j_t)$ is an edge of $G_n$ with both
endpoints in $Y$.
Hence $Y$ is independent if and only if $i_s\le p(a)$,
that is, if and only if \textup{(P2)} holds.

Finally, we show that there is no edge between $X$ and $Y$
if and only if \textup{(P3)} holds.
By Lemma~\ref{lem:triangle}, an edge $(u,v)$ with
$u\in X$ and $v\in Y$ must arise from some $(i_t,j_t)$
such that
\[
i_t\le u<m\qquad\text{and}\qquad
j_t\ge v-(n-r)>p(a).
\]
Conversely, if $i_t<m$ and $j_t>p(a)$, then $i_t>a$
by the definition of $p(a)$.
Thus $i_t\in X$ and $n-r+j_t\in Y$, and
$(i_t,n-r+j_t)\in E(G_n)$ by Lemma~\ref{lem:triangle}.
Consequently, there is no edge between $X$ and $Y$
if and only if $p(m-1)=p(a)$, that is, if and only if
\textup{(P3)} holds.

Therefore $X\cup Y$ is independent in $G_n$ if and only if
\textup{(P2)} and \textup{(P3)} hold.
Since $X\cup Y=N_{G_n^c}(a)$, it follows that $a$ is
simplicial in $G_n^c$ if and only if $a$ is a left pivot
of $\Icc$.
This completes the proof of the proposition.
\end{proof}

\begin{thm}\label{thm:main}
For every $n\ge N_r$, we have
\[
\vv(I_n)=
\begin{cases}
1 & \text{if $\spi(\Icc)=1$ or $\Icc$ has a left or right pivot},\\
2 & \text{otherwise}.
\end{cases}
\]
\end{thm}

\begin{proof}
Recall that $\sigma=\spi(\Icc)$. If $\sigma=1$, then $\vv(I_n)=1$ by
Proposition~\ref{prop:upper}.
Suppose that $\sigma\ge2$.

For $r\le b\le n-r+1$, we have
\[
0\le b-1-i_0=(b+\sigma-1)-j_0\le n-r.
\]
Hence $(b-1,b+\sigma-1)\in E(G_n)$ by
Lemma~\ref{lem:triangle}.
On the other hand, neither $b-1$ nor $b+\sigma-1$
is adjacent to $b$ in $G_n$ by Lemma~\ref{lem:basic}(ii).
Thus no vertex in $[r,n-r+1]$ is simplicial in $G_n^c$.

By Proposition~\ref{prop:pivot}, a vertex $a\in[r-1]$
is simplicial in $G_n^c$ if and only if $a$ is a left
pivot of $\Icc$.
Applying Proposition~\ref{prop:pivot} to the chain
$\Icc^\ast$ and using Lemma~\ref{lem:reverse}, we see
that a vertex $b\in[n-r+2,n]$ is simplicial in $G_n^c$
if and only if $n+1-b$ is a right pivot of $\Icc$.

Consequently, $G_n^c$ has a simplicial vertex if and only
if $\Icc$ has a left or right pivot.
The assertion now follows from Lemma~\ref{lem:cochordal}
and Proposition~\ref{prop:upper}.
\end{proof}

Note that a vertex  of $G_n$ is not simplicial in $G_n^c$
if and only if it is the isolated vertex of an induced
$K_1\sqcup K_2$ in $G_n$. Indeed, by the proof of Lemma \ref{lem:cochordal}, $b$ is simplicial in $G_n^c$ if and only if $[n]\backslash N_{G_n}[b]$ is independent in $G_n$, that is, if and only if there is no edge $\{u,v\}\in E(G_n)$ with $u,v\notin N_{G_n}[b]$; for such an edge, the induced subgraph of $G_n$ on $\{b,u,v\}$ is $K_1\sqcup K_2$ with $b$ isolated.

\begin{cor}\label{cor:corner}
Assume that $n\ge N_r$.
If $j_q=p$, then $\vv(I_n)=1$.
In particular, if $x_1x_r\in I_r$, then $\vv(I_n)=1$.
\end{cor}

\begin{proof}
If $\spi(\Icc)=1$, the assertion follows from
Theorem~\ref{thm:main}.
Suppose that $\spi(\Icc)\ge2$.
Since $j_q=p$, we have $p(a)=p$ for all $a\ge i_1$.
In particular, for $a_0$ as in Lemma~\ref{pivot}, we have
\[
p(a_0)=p(m-1)=p\ge i_s.
\]
Hence $\Icc$ has a left pivot by Lemma~\ref{pivot},
and thus $\vv(I_n)=1$ by Theorem~\ref{thm:main}.

Finally, if $x_1x_r\in I_r$, then $i_1=1$ and $j_q=p=r$.
The last assertion follows.
\end{proof}

\begin{rem}
By \cite[Theorem~7.1]{HNT2024}, $\reg I_n=2$ for $n\gg0$
if and only if either $j_q=p$ or
$\spi(\Icc)=1$ and $\operatorname{indmatch}(G_{3r})=1$,
where $\operatorname{indmatch}$ denotes the induced matching number.
In either case, $\vv(I_n)=1$ for all $n\ge N_r$ by Theorem~\ref{thm:main} and Corollary~\ref{cor:corner}.
The condition $j_q=p$ also plays an important role
in the description of the asymptotic depth of
$R_n/I_n$ in \cite[Theorem~1.2]{HHLNN}.
\end{rem}

We now give several examples illustrating
Theorem~\ref{thm:main}. The first shows that the stable value $2$ is attained and demonstrates how the functions
$\lambda$, $\rho$, and $p$ are used in the pivot criterion.

\begin{exam}\label{ex:anticycle}
Let $\Icc$ be the chain generated by
$I_4=(x_1x_3,x_2x_4)$.
Then $r=4$, $\spi(\Icc)=2$, and $\Icc^\ast=\Icc$.
By Lemma~\ref{lem:triangle}, the edge $(1,3)$ produces
all pairs $(k,l)$ with $l-k\ge2$ and $l\le n-1$,
whereas the edge $(2,4)$ produces all pairs $(k,l)$
with $l-k\ge2$ and $k\ge2$.
Hence $(k,l)\in E(G_n)$ if and only if $l-k\ge2$
and $(k,l)\ne(1,n)$.
Thus $G_n=C_n^c$ is an anticycle for all $n\ge4$.

Since $C_n$ has no simplicial vertex for $n\ge4$,
Lemma~\ref{lem:cochordal} gives $\vv(I_n)\ne1$.
As $N_r=5$, Proposition~\ref{prop:upper} yields
$\vv(I_n)=2$ for all $n\ge5$.
Moreover, $G_4=2K_2$, so $\vv(I_4)=2$.

For $n\ge5$, the pivot criterion gives the same conclusion. 
Indeed, $\lambda(a)=2$ and $\rho(a)=a+2$ for all
$a\ge1$, while
\[
p(a)=
\begin{cases}
3 & \text{if } a=1,\\
4 & \text{if } a\ge2.
\end{cases}
\]
Here $m=3$ and $a_0=1$.
Since $p(a_0)<p(m-1)$, Lemma~\ref{pivot} shows
that $\Icc$ has no left pivot.
As $\Icc^\ast=\Icc$, it has no right pivot either.

Finally, since $C_n$ is not chordal for $n\ge4$,
Fr\"oberg's theorem gives $\reg I_n\ge3$.
Hence $\reg I_n=3$ for $n\gg0$ by
\cite[Theorem~7.1]{HNT2024}.
\end{exam}

By the preceding remark, if $\reg I_n=2$ for $n\gg0$, then $\vv(I_n)=1$ for all $n\ge N_r$.
The next example shows that the converse fails: a chain may have a left pivot, and hence stable $\vv$-number $1$, while $\reg I_n=3$ for $n\gg0$.

\begin{exam}\label{ex:strict}
Let $\Icc$ be the chain generated by
$I_7=(x_1x_3,x_1x_4,x_3x_7)$.
Then $r=7$, $\spi(\Icc)=2$, $j_q=4$, and $p=7$.
Here $m=3$, $a_0=1$, and
\[
p(a_0)=p(m-1)=4\ge i_s=3.
\]
By Lemma~\ref{pivot}, $a_0=1$ is a left pivot of $\Icc$.
Hence $\vv(I_n)=1$ for all $n\ge11$ by
Theorem~\ref{thm:main}.

Indeed, by Lemma~\ref{lem:triangle}, for $n\ge11$ we have
\[
[n]\setminus N_{G_n}[1]=\{2,n-2,n-1,n\},
\]
which is an independent set of $G_n$.

On the other hand, since $j_q\ne p$ and $\spi(\Icc)\ne1$,
it follows from \cite[Theorem~7.1]{HNT2024} that
$\reg I_n=3$ for $n\gg0$.
Hence
\[
\vv(I_n)=1<2=\reg(R_n/I_n)
\]
for $n\gg0$.
\end{exam}

By Theorem~\ref{thm:main}, $\vv(I_n)$ is constant for $n\ge N_r$. The following example shows that $\vv(I_n)$ need not be constant on the interval $[r,N_r]$.

\begin{exam}\label{ex:HKL}
Let $\Icc$ be the chain generated by
$I_6=(x_1x_6,x_2x_5,x_3x_6)$.
This chain also appears in \cite[Example~4.3]{HKL}.
Here $r=6$, $\spi(\Icc)=3$, and $j_q=p=6$.
We claim that
\[
\vv(I_n)=
\begin{cases}
2 & \text{if } n=6,\\
1 & \text{if } n\ge7.
\end{cases}
\]

Indeed, $G_6$ is the disjoint union of a path on three vertices, an edge, and an isolated vertex.
It follows that $G_6^c$ has no simplicial vertex.
Moreover, $\{2,6\}$ is an independent set of $G_6$
whose neighborhood is a vertex cover of $G_6$.
Hence $\vv(I_6)=2$ by Lemma~\ref{lem:JV}.

For $n\ge7$, Lemma~\ref{lem:triangle} gives
\[
N_{G_n}(2)=[5,n].
\]
Thus $[n]\setminus N_{G_n}[2]=\{1,3,4\}$,
which is an independent set of $G_n$.
By Lemma~\ref{lem:JV}(iii), we have $\vv(I_n)=1$
for all $n\ge7$.

This agrees with Theorem~\ref{thm:main}, since
$m=5$, $a_0=2$, and $p(a)=6$ for all $a\ge1$.
In particular, $a_0$ is a left pivot of $\Icc$ by Lemma~\ref{pivot}.
Thus $\vv(I_n)$ need not be constant from the
stability index on.
\end{exam}

For $r=2,3$, the stability threshold $N_r=r$ is minimal by definition. The following example shows that the threshold $N_r$ in Theorem~\ref{thm:main} is also sharp for every $r\ge4$.

\begin{exam}\label{sharp}
Let $r\ge4$ and let $\Icc$ be the chain generated by
$I_r=(x_1x_2,x_{r-1}x_r)$.
By Lemma~\ref{lem:triangle}, for every $n\ge r$,
the graph $G_n$ is the union of the complete graphs on $[1,n-r+2]$ and $[r-1,n]$, together with possibly some isolated vertices.

If $r\le n\le2r-4$, these two complete graphs are disjoint, each having $n-r+2\ge2$ vertices.
An independent set whose neighborhood is a vertex cover
of $G_n$ must meet both complete graphs, and one vertex from each suffices.
Hence $\vv(I_n)=2$ by Lemma~\ref{lem:JV}(ii).

If $n\ge2r-3$, the two complete graphs have at least
one common vertex, which is adjacent to every other vertex of $G_n$.
Thus $\vv(I_n)=1$ by Lemma~\ref{lem:JV}(iii).

Consequently,
\[
\vv(I_n)=
\begin{cases}
2 & \text{if } r\le n\le2r-4,\\
1 & \text{if } n\ge2r-3.
\end{cases}
\]
Since $N_r=2r-3$, the bound in Theorem~\ref{thm:main} is sharp.
\end{exam}

\section{Ordinary and symbolic powers}\label{sec:powers}

We retain the notation of the preceding sections.
The following lemma provides an independent set in $G_n$ whose neighborhood is a vertex cover and whose common neighborhood contains a large clique. We use this construction to determine the $\vv$-numbers of ordinary
and symbolic powers of $I_n$.

\begin{lem}\label{construction}
Let $n\ge N_r$ and $k\ge2$.
If $n-r\ge(k-2)(r-1)$, then $G_n$ contains a nonempty independent set $A$ of size at most two such that
$N_{G_n}(A)$ is a vertex cover and the common neighbors of the vertices in $A$ contain a clique of size $k-1$.
\end{lem}

\begin{proof}
Set $d=n-r$. We use Lemma~\ref{lem:triangle}
throughout the proof. In particular, if
$u,v\in[i_0,d+j_0]$ and $v-u\ge\sigma$,
then $(u,v)\in E(G_n)$.

\Needspace{4\baselineskip}
\smallskip\noindent\textit{Case 1.} $i_s<m$.

Choose edges $(e,m)$ and $(i_s,f)$ of $G_r$ and put
$A=\{e,i_s\}$.
Since no edge of $G_n$ has its larger endpoint smaller than $m$, the set $A$ is independent.
The neighbors of $e$ include $[m,d+m]$, and those of $i_s$ include $[f,d+f]$.
Since $f\le r\le d+m+1$, these two intervals together cover $[m,d+f]$.

Choose an edge $(i_t,p)$ of $G_r$.
The neighbors of $i_s$ also include $[i_s+p-i_t,d+p]$.
Since
\[
i_s+p-i_t\le m+r-2\le d+m+1,
\]
we obtain $[m,d+p]\subseteq N_{G_n}(A)$.
As the larger endpoint of every edge of $G_n$ belongs to $[m,d+p]$, the set $N_{G_n}(A)$ is a vertex cover of $G_n$.

If $k=2$ and $m=2$, then $e=i_s=1$ and the vertex $2$ is a common neighbor of the vertices in $A$.
Hence the assertion holds in this case.

In all other cases, either $m\ge3$ or $k\ge3$.
Since $d\ge r-3$ and $d\ge(k-2)(r-1)$,
we have $d+m\ge r$.
Both $e$ and $i_s$ are adjacent to every vertex in $[r,d+m]$.
Consider the set
\[
C=\{r,r+\sigma,\ldots,r+(k-2)\sigma\}.
\]
For $k\ge3$, since
\[
r-m\le r-1-\sigma
\le(k-2)(r-1-\sigma),
\]
we obtain
\[
r+(k-2)\sigma\le m+(k-2)(r-1)\le d+m.
\]
The same inequality holds for $k=2$ since $d+m\ge r$.
As $m\le j_0$, we have
$C\subseteq[r,d+m]\subseteq[i_0,d+j_0]$.
Thus $C$ is a clique of size $k-1$ contained in the common neighborhood of the vertices in $A$.

\smallskip\noindent\textit{Case 2.} $i_s\ge m$.

Let $a,b,c$ and $A$ be as in Proposition~\ref{prop:upper}.
Since $\sigma+1\le m\le i_s\le r-\sigma$,
we have $2\sigma+1\le r$.
Put $z=b+\sigma$.

Suppose first that $k=2$.
If $\sigma=1$, then $A$ is a singleton. Since
$N_{G_n}(A)$ is a vertex cover of the nonempty graph $G_n$, the vertex in $A$ has a neighbor, as required.

Assume that $\sigma\ge2$.
Since $b\le r-1$, $i_0\ge1$ and $d\ge r-3$,
we have $z\le d+j_0$ unless
$b=r-1$, $i_0=1$ and $d=r-3$.

In the exceptional case, we have
$a=b-\sigma+1=r-\sigma$.
Since $a\le i_s\le r-\sigma$ and $a>i_0$,
it follows that $a=i_s=c$.
As $r-c=\sigma$, any edge of $G_r$ starting at $c$ must end at $r$. Thus $(c,r)\in E(G_r)$.

Since $d=r-3\ge\sigma-1$, we have
$z=r+\sigma-1\le d+r$.
Hence both $a$ and $b$ are adjacent to $z$ by
Lemma~\ref{lem:triangle} applied to $(c,r)$.

In the remaining cases, both $a$ and $b$ are adjacent to $z$ by Lemma~\ref{lem:triangle} applied to $(i_0,j_0)$.
This completes the argument for $k=2$.

Now let $k\ge3$. Since $d\ge(k-2)(r-1)$ and
$2\sigma\le r$, we have $z\le d+j_0$.

If $a=i_0$, take
\[
C=\{z,z+\sigma,\ldots,z+(k-2)\sigma\}.
\]
Since
\[
(k-1)\sigma-1\le(k-2)(r-1)\le d,
\]
the last vertex of $C$ is at most $d+j_0$.
By Lemma~\ref{lem:triangle} applied to $(i_0,j_0)$,
$C$ is a clique and every vertex of $C$ is adjacent to both $a$ and $b$.

Suppose now that $a>i_0$, so $a=c$.
Choose an edge $(c,e)\in E(G_r)$ with $e\ge i_s$
and put $\delta=e-c$.
Take
\[
C=\{z,z+\delta,\ldots,z+(k-2)\delta\}.
\]
The last vertex of $C$ is at most $d+e$, since
\[
z-c+(k-3)\delta
=2\sigma-1+(k-3)\delta
\le(k-2)(r-1)\le d.
\]
All vertices in $C\cup A$ belong to $[c,d+e]$.
The distances between distinct vertices of $C$ are at least $\delta$, and
\[
z+\delta-b=\sigma+\delta\ge\delta.
\]
Hence, by Lemma~\ref{lem:triangle} applied to $(c,e)$,
$C$ is a clique and every vertex of $C\setminus\{z\}$
is adjacent to both $a$ and $b$.
Finally, $z$ is adjacent to both $a$ and $b$ by
Lemma~\ref{lem:triangle} applied to $(i_0,j_0)$,
since $z\le d+j_0$.

In either case, $C$ has size $k-1$ and is contained in the common neighborhood of the vertices in $A$.
This completes the proof.
\end{proof}
 
For $r\ge2$, let $\mathfrak C_r$ denote the class of
$\Inc$-invariant chains of eventually nonzero edge ideals
with stability index $r$. For $n\ge r$, set
\[
q_{r,n}=\left\lfloor\frac{n-1}{r-1}\right\rfloor.
\]
\begin{thm}\label{powers}
Let $r\ge2$ and $k\ge2$.   We have
\begin{align*}
\min_{\Icc\in\mathfrak C_r}\vv(I_n^{(k)})
&=k+\left\lceil\frac{k-1}{n-1}\right\rceil
&&\text{for }n\ge r,\\
\max_{\Icc\in\mathfrak C_r}\vv(I_n^{(k)})
&=k+\left\lceil\frac{k-1}{q_{r,n}}\right\rceil
&&\text{for }n\ge N_r.
\end{align*}
 For each $r$, the minimum and the maximum   are attained by fixed chains for all admissible pairs $(n,k)$.
\end{thm} 

\begin{proof} Let $\Icc\in\mathfrak C_r$. By Lemma~\ref{lem:coloring},
	applied to the coloring of $G_n$ by singletons, we have
	\[
	\vv(I_n^{(k)})\ge
	k+\left\lceil\frac{k-1}{n-1}\right\rceil
	\qquad\text{for all }n\ge r.
	\]
	
	Now let $n\ge N_r$.
	Since $n-r\ge(q_{r,n}-1)(r-1)$,
	Lemma~\ref{construction}, applied with exponent $q_{r,n}+1$, provides a nonempty independent set $A$ of size at most two whose neighborhood is a vertex cover of $G_n$, and a clique $C$ of size $q_{r,n}$ in the common neighborhood of the vertices in $A$.
By Lemma~\ref{lem:clique-upper}, we obtain
\[
\vv(I_n^{(k)})\le
k+\left\lceil\frac{k-1}{q_{r,n}}\right\rceil
\qquad\text{for all }n\ge N_r.
\]

To prove that both bounds are attained, we consider two chains generated as in Notation~\ref{notn:chain}(4).
Since $I_{r-1}=0\ne I_r$ in both constructions, their stability index is exactly $r$.

First, let $I_r=I(K_r)$. Then $I_n=I(K_n)$ for all $n\ge r$. In $K_n$, take $A$ to be a singleton and $C$ to be the set of the remaining $n-1$ vertices.
By Lemmas~\ref{lem:coloring} and~\ref{lem:clique-upper},
\[
\vv(I_n^{(k)})=
k+\left\lceil\frac{k-1}{n-1}\right\rceil
\qquad\text{for all }n\ge r.
\]
Thus the lower bound is attained. The same formula for complete graphs was obtained in
\cite[Theorem~3.3]{CHJV26}.

Next, let $I_r=(x_1x_r)$. By Lemma~\ref{lem:triangle},
two vertices of $G_n$ are adjacent if and only if their distance in the natural ordering is at least $r-1$.
Partition $[n]$ into consecutive blocks of size $r-1$, with the last block possibly shorter.
This gives a proper coloring of $G_n$ with
\[
\left\lceil\frac{n}{r-1}\right\rceil
=q_{r,n}+1
\]
colors. By Lemma~\ref{lem:coloring},
\[
\vv(I_n^{(k)})\ge
k+\left\lceil\frac{k-1}{q_{r,n}}\right\rceil.
\]
Together with the upper bound proved above, this shows that the maximum is attained by this chain for all $n\ge N_r$.  
\end{proof}

\begin{thm}\label{cor:second-powers}
Let $k\ge2$ and set
\[
M_{r,k}=\max\{N_r,1+(k-1)(r-1)\}.
\]
Then
\begin{enumerate}[label=\textup{(\roman*)}]
\item $\vv(I_n^k)=2k-1$ for all $n\ge N_r$;
\item $\vv(I_n^{(k)})=k+1$ for all $n\ge M_{r,k}$.
\end{enumerate}
Both thresholds are optimal uniformly over
$\mathfrak C_r$ among thresholds at least $r$.
In particular, for $n\ge N_r$,
\[
\vv(I_n^2)=\vv(I_n^{(2)})=3
\qquad\text{and}\qquad
\operatorname{vstab}(I_n)=\vv(I_n).
\]
\end{thm}
\begin{proof} Let $n\ge N_r$. Lemma \ref{construction}, applied with exponent 2, provides a nonempty independent set $A$ of size at most two whose neighborhood is a vertex cover of $G_n$, and a
common neighbor of the vertices in $A$.  Proposition~\ref{prop:power-criterion}(i) gives
$\vv(I_n^k)=2k-1$, proving (i).

For \textup{(ii)}, if $n\ge M_{r,k}$, then $n\ge N_r$
and $q_{r,n}\ge k-1$.
Hence both extrema in Theorem~\ref{powers}  equal $k+1$.

To prove sharpness, first suppose that $r\ge4$.
At $n=2r-4=N_r-1$, the graph in Example~\ref{sharp}
is the disjoint union of two complete graphs of order
$r-2$.
By Lemma~\ref{lem:two-cliques},
\[
\vv(I_{2r-4}^k)=2k
\qquad\text{and}\qquad
\vv(I_{2r-4}^{(2)})=4.
\]
This proves the optimality of $N_r$ in \textup{(i)} and of $M_{r,2}=N_r$ in \textup{(ii)}.
For $r=2,3$, we have $N_r=r$, so the corresponding thresholds are minimal by definition.

Now let $k\ge3$.
Since $1+(k-1)(r-1)>N_r$, we have
\[
n:=M_{r,k}-1\ge N_r
\qquad\text{and}\qquad q_{r,n}<k-1.
\]
The chain generated by $I_r=(x_1x_r)$ attains the maximum in Theorem~\ref{powers}.
Consequently,
\[
\vv(I_n^{(k)})=
k+\left\lceil\frac{k-1}{q_{r,n}}\right\rceil>k+1.
\]
Thus $M_{r,k}$ is optimal.

Finally, for $n\ge N_r$, part \textup{(i)} gives
$\vv(I_n^k)=2k-1$ for all $k\ge2$.
Since $\vv(I_n)\in\{1,2\}$ by Theorem~\ref{thm:main},
the $\vv$-stability index of $I_n$ is $1$ if
$\vv(I_n)=1$ and $2$ if $\vv(I_n)=2$.
Hence $\operatorname{vstab}(I_n)=\vv(I_n)$.
\end{proof}

Finally, for chains generated by a single edge, we compute the $\vv$-numbers of the ideals and of their ordinary and symbolic powers.

\begin{exam}
Suppose $I_r=(x_ix_j)$ with $1\le i<j\le r$,
and put $\sigma=j-i$.
For every $n\ge r$ and $k\ge2$,
\[
\vv(I_n)=1,\qquad \vv(I_n^k)=2k-1,\qquad
\vv(I_n^{(k)})=
k+\left\lceil\frac{k-1}{1+\lfloor(n-r)/\sigma\rfloor}
\right\rceil.
\]

Indeed, by Lemma~\ref{lem:triangle}, two vertices in
$[i,n-r+j]$ are adjacent in $G_n$ if and only if their
distance is at least $\sigma$, and all other vertices
are isolated.
The neighborhood of $i$ is a vertex cover of $G_n$.
Thus Lemma~\ref{lem:JV}(iii) and
Proposition~\ref{prop:power-criterion}(i) give
$\vv(I_n)=1$ and $\vv(I_n^k)=2k-1$.

For the symbolic power, set
\[
q=1+\left\lfloor\frac{n-r}{\sigma}\right\rfloor.
\]
The vertices $i+\sigma,i+2\sigma,\ldots,i+q\sigma$
form a clique in $N_{G_n}(i)$.
Partitioning $[i,n-r+j]$ into consecutive blocks of
size $\sigma$, with the last block possibly shorter, and assigning any of the resulting colors to the isolated vertices, we obtain a proper coloring of $G_n$ with $q+1$ colors.
By Lemmas~\ref{lem:coloring} and~\ref{lem:clique-upper},
we obtain
\[
\vv(I_n^{(k)})
=k+\left\lceil\frac{k-1}{q}\right\rceil.
\]
\end{exam}

\section*{Acknowledgements}
The first author was supported by the Vietnam National Program for the Development of Mathematics 2021--2030 under grant number B2027-CTT-02. The second author was supported by the Vietnam National Foundation for Science and Technology Development (NAFOSTED) under grant number 101.04-2025.49.

\section*{Declarations}

\noindent\textbf{Competing interests}

\noindent The authors declare that they have no competing
interests.

\medskip
\noindent\textbf{Ethical approval and consent to participate}

\noindent Not applicable.

\medskip
\noindent\textbf{Consent for publication}

\noindent Not applicable.

\medskip
\noindent\textbf{Availability of data, code and materials}

\noindent Data sharing is not applicable to this article,
as no datasets were generated or analyzed during this study.

\medskip
\noindent\textbf{Authors' contributions}

\noindent All authors contributed equally to this work.

\end{document}